\documentclass{article}
\usepackage{amssymb,amsmath,amsfonts,amsthm}
\usepackage{latexsym}
\usepackage{mathrsfs}
\usepackage{graphics}
\usepackage{tikz}
\usetikzlibrary{shapes,arrows,calc}
\usepackage{indentfirst}

\usepackage{hyperref}

\usepackage{enumerate}
\usepackage{mathtools}
\usepackage{comment}
\usepackage{xparse}
\usepackage{bm}
\usepackage{subcaption}
\usepackage{caption}
\usepackage{graphicx} 
\usetikzlibrary{positioning} 
\hypersetup{colorlinks = true, linkcolor = blue, citecolor = blue, urlcolor = blue}
\usepackage{float}
\usepackage[section]{placeins}

\allowdisplaybreaks

\newtheorem*{thm*}{Theorem}
\newtheorem{thm}{Theorem}
\newtheorem{lem}[thm]{Lemma}

\newtheorem{cor}[thm]{Corollary}

\newcommand{\N}{\mathbb{N}}

\newcommand{\col}{\mathrm{col}}

\usepackage[margin=1in]{geometry}
\usepackage{amsmath,amssymb}
\usepackage{amsthm}

\newtheorem*{claim*}{Claim}

\usepackage{xparse} 
\usepackage{etoolbox}
\NewDocumentCommand{\angles}{mmO{1}}{%
  \ensuremath{%
    \ifcase\numexpr#3\relax
      \PackageError{angles}{Nesting level must be >= 1}{You passed #3}%
    \or
      #1\langle #2 \rangle
    \or
      #1\langle\langle #2 \rangle\rangle
    \or
      #1\langle\langle\langle #2 \rangle\rangle\rangle
    \else
      \PackageError{angles}{Unsupported nesting level #3}{Only nesting levels 1--3 are supported}
    \fi
  }%
}
\usetikzlibrary{fit,matrix,positioning,backgrounds,shapes.geometric}
\newsavebox{\KTwoFourFigureBox}

\begin{document}
\title{Lower Bounds on the DP Color Function via Degeneracy}

\author{ 
Elvin Lin\thanks{School of Computing, University of South Alabama, Mobile, AL, USA
(el2123@jagmail.southalabama.edu)
}
\and
Jeffrey A. Mudrock \thanks{Department of Mathematics and Statistics,
University of South Alabama, Mobile, AL, USA
(mudrock@southalabama.edu)}
}

\maketitle
\begin{abstract}
DP-coloring (also known as correspondence coloring) is a generalization of list coloring. The DP color function of a graph $G$, denoted by $P_{DP}(G,m)$, is the minimum number of DP-colorings of $G$ over all $m$-fold covers of $G$. In this paper, we use degeneracy and elementary inequalities to establish a sharp lower bound on the DP color function of a multigraph in terms of its order, size, and coloring number. As a consequence, if $G$ is an $n$-vertex multigraph and $m\geq 2$ is at least the coloring number of $G$, then $P_{DP}(G,m)\geq m^{n-(|E(G)|/(m-1))}$. As an application, we prove a conjecture of Dahlberg, Kaul, and Mudrock by showing that if $G$ is an $n$-vertex triangle-free planar simple graph with $n\geq 3$, then $P_{DP}(G,4)\geq 4^{(n+4)/3}$.


\end{abstract}

\section{Introduction}\label{intro}
We begin by establishing some terminology, notation, and conventions that will be used throughout this paper. All graphs considered in this paper are nonempty, finite, undirected, loopless multigraphs unless otherwise stated. For the purposes of this paper, a \emph{simple graph} is a multigraph without any parallel edges between vertices. Generally speaking, we follow West~\cite{W01} for terminology and notation. The set of natural numbers is $\N=\{1,2,\ldots\}$. For $m,n\in\N$ with $m\leq n$, we write $[m:n]$ for the set $\{m,m+1,\ldots,n\}$ and $[n]$ for the set $[1:n]$. For a graph $G$, we use $V(G)$ and $E(G)$ to denote its vertex set and edge set, respectively. The \emph{order} and \emph{size} of $G$ are given by $|V(G)|$ and $|E(G)|$, respectively. We write $H\subseteq G$ whenever $H$ is a subgraph of $G$. If $G$ is a graph and $S\subseteq V(G)$, we use $G[S]$ for the subgraph of $G$ induced by $S$, and we use $N_G(S)$ for the set of all vertices in $V(G)$ that are adjacent in $G$ to at least one vertex in $S$. When $u,v\in V(G)$, we use $E_G(u,v)$ to denote the set of edges in $E(G)$ with endpoints $u$ and $v$ (note $E_G(u,v)=E_G(v,u)$), and we let $e_G(u,v)$ denote the number of elements in $E_G(u,v)$. The \emph{underlying graph} of a multigraph $G$ is the simple graph formed from $G$ by deleting edges so that $e_G(u,v)$ is reduced to 1 whenever $u$ and $v$ are adjacent. When $G$ is a simple graph, we can refer to edges by their endpoints; for example, if $u$ and $v$ are adjacent in the simple graph $G$, $uv$ or $vu$ refers to the edge between $u$ and $v$.

\subsection{List Coloring and DP-Coloring}
In classical vertex coloring we wish to color the vertices of a graph $G$ with up to $m$ colors from $[m]$ so that adjacent vertices receive different colors, a so-called \emph{proper $m$-coloring}. List coloring is a well-known variation on classical vertex coloring that was introduced independently by Vizing~\cite{V76} and Erd\H{o}s, Rubin, and Taylor~\cite{ET79} in the 1970s. For list coloring, we associate a \emph{list assignment} $L$ with a graph $G$ such that each vertex $v\in V(G)$ is assigned a list of colors $L(v)$ (we say $L$ is a list assignment for $G$). Then, $G$ is \emph{$L$-colorable} if there exists a proper coloring $f$ of $G$ such that $f(v)\in L(v)$ for each $v\in V(G)$ (we refer to $f$ as a \emph{proper $L$-coloring} of $G$). A list assignment $L$ is called an \emph{$m$-assignment} for $G$ if $|L(v)|=m$ for each $v\in V(G)$. We say $G$ is \emph{$m$-choosable} if $G$ is $L$-colorable whenever $L$ is an $m$-assignment for $G$.

In 2015, Dvo\v{r}\'{a}k and Postle~\cite{DP15} introduced a generalization of list coloring called \emph{DP-coloring} (they called it \emph{correspondence coloring}) in order to prove that every planar graph without cycles of lengths 4 to 8 is 3-choosable. Intuitively, DP-coloring is a variation on list coloring where each vertex in the graph still gets a list of colors, but the identification of colors can change from edge to edge. Due to this property, DP-coloring a multigraph is not equivalent to DP-coloring its underlying graph in general. We now give the formal definition of DP-coloring for multigraphs, following~\cite{M21}.

Suppose $G$ is a multigraph. A \emph{cover} of $G$ is a triple $\mathcal{H}=(L,H,M)$ where $L$ is a function that assigns to each element of $V(G)$ a nonempty finite set, $H$ is a multigraph with vertex set $\bigcup_{v\in V(G)}L(v)$, and $M$ is a function that assigns to each $e\in E(G)$ a matching $M(e)$ in $H$ with the property that each edge in $M(e)$ has one endpoint in $L(u)$ and one endpoint in $L(v)$ where $u$ and $v$ are the endpoints of $e$. Moreover, $L$, $H$, and $M$ satisfy the following conditions:
\begin{enumerate}[(1)]
    \item For distinct vertices $u,v\in V(G)$, $L(u)\cap L(v)=\emptyset$;
    \item For every $u\in V(G)$, $H[L(u)]$ is a complete simple graph;
    \item For distinct edges $e_1,e_2\in E(G)$, $M(e_1)\cap M(e_2)=\emptyset$;
    \item For distinct vertices $u,v\in V(G)$, the set of edges between $L(u)$ and $L(v)$ in $H$ is $\bigcup_{e\in E_G(u,v)}M(e)$.
\end{enumerate}
Note that $H$ may contain parallel edges when $G$ is a multigraph, but $H$ must be simple when $G$ is simple.

Suppose $\mathcal{H}=(L,H,M)$ is a cover of $G$. An \emph{$\mathcal{H}$-coloring} of $G$ is an independent set in $H$ of size $|V(G)|$. It is immediately clear that an independent set $I\subseteq V(H)$ is an $\mathcal{H}$-coloring of $G$ if and only if $|I\cap L(u)|=1$ for each $u\in V(G)$. We say $\mathcal{H}$ is \emph{$m$-fold} if $|L(u)|=m$ for each $u\in V(G)$. Moreover, we say that $\mathcal{H}$ is a \emph{full $m$-fold cover} of $G$ if $M(e)$ is a perfect matching for each $e\in E(G)$. We say $G$ is \emph{DP-$m$-colorable} if $G$ has an $\mathcal{H}$-coloring whenever $\mathcal{H}$ is an $m$-fold cover of $G$.

\subsection{Counting Colorings and the Coloring Number}
The \emph{chromatic number} of a graph $G$, denoted by $\chi(G)$, is the smallest $m\in\N$ such that a proper $m$-coloring of $G$ exists. The \emph{list chromatic number} (resp. \emph{DP-chromatic number}) of $G$, denoted by $\chi_\ell(G)$ (resp. $\chi_{DP}(G)$), is the smallest $m\in\N$ such that $G$ is $m$-choosable (resp. DP-$m$-colorable). It is easy to see that $\chi(G)\leq\chi_\ell(G)\leq\chi_{DP}(G)$.

In 1912 Birkhoff~\cite{B12} introduced the notion of the chromatic polynomial in hopes of using it to make progress on the four color problem. For $m\in\N$, the \emph{chromatic polynomial} of a graph $G$, denoted by $P(G,m)$, is the number of proper $m$-colorings of $G$. The notion of chromatic polynomial was extended to list coloring in the 1990s (see~\cite{AS90}). Specifically, if $L$ is a list assignment for $G$, we use $P(G,L)$ to denote the number of proper $L$-colorings of $G$. The \emph{list color function} of $G$, denoted by $P_\ell(G,m)$, is the minimum value of $P(G,L)$ where the minimum is taken over all $m$-assignments $L$ for $G$.

In 2019, Kaul and the second named author~\cite{KM19} introduced a DP-coloring analogue of the chromatic polynomial called the DP color function in hopes of gaining a better understanding of DP-coloring and using it as a tool for making progress on some open questions related to list color functions. The definition of the DP color function was subsequently extended to multigraphs in~\cite{M21}. Specifically, suppose $\mathcal{H}=(L,H,M)$ is a cover of a graph $G$. Let $P_{DP}(G,\mathcal{H})$ be the number of $\mathcal{H}$-colorings of $G$. Then, the \emph{DP color function} of $G$, denoted by $P_{DP}(G,m)$, is the minimum value of $P_{DP}(G,\mathcal{H})$ where the minimum is taken over all full $m$-fold covers $\mathcal{H}$ of $G$. It is easy to see that for each $m\in\N$,
\[P_{DP}(G,m)\leq P_\ell(G,m)\leq P(G,m).\]

The \emph{coloring number} of an $n$-vertex graph $G$, denoted by $\col(G)$, is the smallest $k\in\N$ such that there exists an ordering $v_1,\ldots,v_n$ of the elements of $V(G)$ with the property that for each $i\in[n]$, there are at most $k-1$ edges with $v_i$ as an endpoint and some vertex preceding $v_i$ in the ordering as the other endpoint. It is well-known that $\col(G)=1+\max_{H\subseteq G}\delta(H)$, where $\delta(H)$ denotes the minimum degree of $H$ (with degrees counted according to edge multiplicity). A graph $G$ is said to be \emph{$d$-degenerate} if $\col(G)\leq d+1$. It is easy to prove that $\chi(G)\leq\chi_\ell(G)\leq\chi_{DP}(G)\leq\col(G)$. The coloring number of a graph will play a central role in our study of lower bounds on its DP color function.

\subsection{Results and Outline of the Paper}
We now present an outline of the paper. In Section~\ref{proofs}, we establish some general lower bounds on the DP color function of a graph in terms of its order, size, and coloring number. Our main tools in establishing these bounds are a well-known lower bound on the DP color function that is obtained via a greedy coloring argument (see~\cite{KM19,M21}) and some elementary inequalities. We begin by proving the following result.

\begin{thm}\label{genCon7}
Suppose $d,m,n\in\N$ with $m\geq d+1$, and suppose $G$ is a $d$-degenerate graph on $n$ vertices. Let $|E(G)|=qd+r$ where $q$ and $r$ are nonnegative integers with $r<d$. Then,
\[P_{DP}(G,m)\geq m^{n-q-1}(m-d)^q(m-r)\geq m^{n-\frac{|E(G)|}{d}}(m-d)^{\frac{|E(G)|}{d}}.\]
Moreover, the first inequality is best possible in the sense that for any nonnegative integer $s$ satisfying $s\leq d(n-1)$, there exists a $d$-degenerate graph on $n$ vertices with $s$ edges for which equality holds in the first inequality.
\end{thm}

While the first lower bound in Theorem~\ref{genCon7} is generally stronger than the second, the second lower bound will be particularly useful when working with families of graphs for which good upper bounds on their coloring number and size are known. In particular, taking $d=m-1$ in Theorem~\ref{genCon7} immediately yields the following result.

\begin{cor}\label{SimpleGraphProp}
Suppose $G$ is a graph on $n$ vertices and $m\geq\max\{2,\col(G)\}$. Then,
\[P_{DP}(G,m)\geq m^{n-\frac{|E(G)|}{m-1}}.\]
\end{cor}

Interestingly, the lower bound in Corollary~\ref{SimpleGraphProp} is of the same form as the lower bound on the list color function obtained via the polynomial method in Proposition 14 of~\cite{DKM23}. Moreover, whenever the hypotheses of Corollary~\ref{SimpleGraphProp} and either part of Theorem 3 of~\cite{DKM23} are satisfied, the lower bound provided by Corollary~\ref{SimpleGraphProp} is at least as good as the corresponding lower bound in Theorem 3 of~\cite{DKM23}. Our approach also has the advantage of not requiring the number of colors to be a power of a prime. On the other hand, the lower bounds on the DP color function obtained via the polynomial method in~\cite{DKM23} can be applied to graphs whose coloring numbers exceed the number of colors available.

In Section~\ref{improvements}, we present several applications of our results to families of planar graphs. One of our primary motivations for studying lower bounds on the DP color function via degeneracy is a conjecture of Dahlberg, Kaul, and the second-named author~\cite{DKM23} (see Conjecture 7 in~\cite{DKM23}) which asserts that there exists a constant $c>1$ such that for any triangle-free planar simple graph $G$ on $n$ vertices, $P_{DP}(G,4)\geq c^n$. We prove this conjecture~\footnote{While preparing this manuscript, we became aware of an AI-generated argument posted on ProbXiv on August 17, 2026 (see~\cite{ProbXiv26}), which establishes this conjecture using a greedy counting argument and an elementary inequality. Our results were obtained independently of this argument.} by establishing the following.

\begin{thm}\label{C7}
Suppose $G$ is a triangle-free planar simple graph on $n$ vertices with $n\geq 3$. Then, for each integer $m\geq 4$,
\[P_{DP}(G,m)\geq m^{\frac{n+4}{3}}(m-3)^{\frac{2n-4}{3}}.\]
Consequently, for any triangle-free planar simple graph $G$ on $n$ vertices, $P_{DP}(G,4)\geq 4^{n/3}$.
\end{thm}

Notice that Theorem~\ref{C7} establishes the aforementioned conjecture with $c=4^{1/3}$. Interestingly, the lower bound on $P_{DP}(G,4)$ in Theorem~\ref{C7} is precisely the lower bound on the list color function and the signed color function of triangle-free planar graphs established via the polynomial method in Theorem 8 of~\cite{DKM23}. Thus, our elementary approach not only yields a stronger result in the context of DP-coloring but also provides an alternative proof of these earlier lower bounds. We conclude the paper by applying our results to planar simple graphs without cycles of lengths 4 or 5 and planar simple graphs of girth at least 5.

\section{General Lower Bounds on the DP Color Function}\label{proofs}

In this section we prove Theorem~\ref{genCon7}. Our main tools in proving Theorem~\ref{genCon7} are the following well-known lower bound on the DP color function of a graph (see Proposition 20 in~\cite{KM19} and Proposition 10 in~\cite{M21}) and Jensen's inequality. For the sake of completeness, we include a proof of the following lemma.

\begin{lem}\label{P20:MG}
Suppose $G$ is a graph and $v_1,\ldots,v_n$ is an ordering of the elements of $V(G)$ such that for each $i\in[n]$, there are $d_i$ edges with $v_i$ as an endpoint and some vertex preceding $v_i$ in the ordering as the other endpoint. If $m>\max_{i\in[n]}d_i$, then
\[P_{DP}(G,m)\geq\prod_{i=1}^n(m-d_i).\]
\end{lem}
\begin{proof}
Assume that $\mathcal{H}=(L,H,M)$ is an arbitrary full $m$-fold cover of $G$. We can greedily construct an $\mathcal{H}$-coloring $I$ of $G$ as follows. First, choose a vertex from $L(v_1)$ and place it in $I$. There are clearly $m$ ways to complete this first step. Then, proceeding inductively, for each $t\in[n]-\{1\}$, notice that at most $d_t$ elements of $L(v_t)$ are adjacent in $H$ to an element already in $I$. So, choose an element of $L(v_t)$ that is not adjacent in $H$ to any element already in $I$ and place it in $I$ (such an element must exist since $m-d_t\geq 1$). There are at least $m-d_t$ ways this $t$th step can be completed. Thus, there are at least $\prod_{i=1}^n(m-d_i)$ distinct $\mathcal{H}$-colorings of $G$ that can be constructed using this greedy procedure. The desired result follows.
\end{proof}

We are now ready to prove Theorem~\ref{genCon7}.

\begin{proof}[Proof of Theorem~\ref{genCon7}]
Since $G$ is $d$-degenerate, we know there exists an ordering $v_1,\ldots,v_n$ of the elements of $V(G)$ such that if $d_i$ is the number of edges with $v_i$ as an endpoint and some vertex preceding $v_i$ in the ordering as the other endpoint for each $i\in[n]$, then $d_i\in\{0,1,\ldots,d\}$ for each $i\in[n]$. Also, notice that $\sum_{i=1}^n d_i=|E(G)|$ and $d_1=0$, so $|E(G)|\leq d(n-1)$.  By Lemma~\ref{P20:MG},
\[P_{DP}(G,m)\geq\prod_{i=1}^n(m-d_i).\]
We will first show that
\[\prod_{i=1}^n(m-d_i)\geq m^{n-q-1}(m-d)^q(m-r).\]
To see why this inequality holds, consider the problem of minimizing $\prod_{i=1}^n(m-a_i)$ over all sequences of integers $a_1,\ldots,a_n$ satisfying $0\leq a_i\leq d$ for each $i\in[n]$ and $\sum_{i=1}^n a_i=|E(G)|$. Suppose $a_1,\ldots,a_n$ is such a sequence for which this product is minimum. We claim that at most one term of this sequence is not in $\{0,d\}$. Suppose, for the sake of contradiction, there exist distinct $i,j\in[n]$ such that $1\leq a_i\leq a_j\leq d-1$. Notice that replacing $a_i$ with $a_i-1$ and $a_j$ with $a_j+1$ yields another sequence satisfying the aforementioned conditions. However,
\[(m-a_i)(m-a_j)-(m-a_i+1)(m-a_j-1)=a_j-a_i+1>0.\]
Since each factor in the product is positive, this contradicts the minimality of $\prod_{i=1}^n(m-a_i)$. So, our claim holds. Since $|E(G)|=qd+r$ where $0\leq r<d$, we conclude that the sequence $a_1,\ldots,a_n$ consists of $q$ terms equal to $d$, one term equal to $r$, and $n-q-1$ terms equal to 0 (note that when $r=0$, there are $n-q$ entries equal to 0). Consequently,
\[P_{DP}(G,m)\geq\prod_{i=1}^n(m-d_i)\geq m^{n-q-1}(m-d)^q(m-r).\]

Next, consider the concave function $f(x)=\log(m-x)$ where $x\in[0,d]$. Notice that $r/d\in[0,1]$. Let $\lambda=r/d$. Some basic calculations and Jensen's inequality for concave functions yield
\begin{align*}
\log(m-r)=f(r)=f((1-\lambda)0+\lambda d)\geq(1-\lambda)f(0)+\lambda f(d)=\left(1-\frac{r}{d}\right)\log m+\frac{r}{d}\log(m-d).
\end{align*}
Consequently, $m-r\geq m^{1-\frac{r}{d}}(m-d)^{\frac{r}{d}}$. This along with the fact that $|E(G)|=qd+r$ implies
\begin{align*}
m^{n-q-1}(m-d)^q(m-r)\geq m^{n-q-1}(m-d)^qm^{1-\frac{r}{d}}(m-d)^{\frac{r}{d}}&=m^{n-\left(q+\frac{r}{d}\right)}(m-d)^{q+\frac{r}{d}}\\
&=m^{n-\frac{|E(G)|}{d}}(m-d)^{\frac{|E(G)|}{d}}
\end{align*}
as desired.

Finally, we show that the first inequality in the statement of the theorem is best possible. Suppose $s$ is a nonnegative integer satisfying $s\leq d(n-1)$, and let $s=qd+r$ where $q$ and $r$ are nonnegative integers with $r<d$. Let $G$ be the graph with vertex set $\{v_1, \dots, v_n\}$ obtained by constructing its edges as follows.  For each $i \in [q+1]-\{1\}$ add $d$ parallel edges between $v_1$ and $v_i$. If $r>0$, add $r$ parallel edges between $v_1$ and $v_{q+2}$. Since $1+(s/d) \leq n$, this construction is possible. Clearly, $G$ is a $d$-degenerate graph on $n$ vertices with $s$ edges.

If $s=0$, it is immediately clear that $P_{DP}(G,m)=m^n$. If $s>0$, notice that $G$ has exactly one component containing an edge and the underlying graph of this component is a tree. Since each isolated vertex of $G$ contributes a factor of $m$ to its DP color function, Proposition~11 in~\cite{M21} implies
\[P_{DP}(G,m)=m^{n-q-1}(m-d)^q(m-r).\]
So, in either case, equality holds in the first inequality in the statement of the theorem.
\end{proof}

As was mentioned in Section~\ref{intro}, taking $d=m-1$ in Theorem~\ref{genCon7} immediately yields Corollary~\ref{SimpleGraphProp}.

\section{Applications to Planar Graphs}\label{improvements}

In this section we present several applications of Theorem~\ref{genCon7} to families of planar simple graphs. We begin by proving Theorem~\ref{C7} which, as was mentioned in Section~\ref{intro}, establishes a conjecture of Dahlberg, Kaul, and the second-named author~\cite{DKM23} concerning the existence of exponentially many DP-4-colorings of triangle-free planar graphs.

\begin{proof}[Proof of Theorem~\ref{C7}]
Suppose $G$ is a triangle-free planar simple graph on $n$ vertices with $n\geq 3$. By a well-known bound on the size of triangle-free planar simple graphs (see e.g.,~\cite{W01}), we know that $|E(G)|\leq 2n-4$. This implies that $G$ has a vertex of degree at most 3. Since every subgraph of $G$ is also a triangle-free planar simple graph, and any simple graph on fewer than three vertices has maximum degree at most 1, we may conclude that $G$ is 3-degenerate. Consequently, by Theorem~\ref{genCon7}, for each integer $m\geq 4$,
\begin{align*}
P_{DP}(G,m) \geq m^{n-\frac{|E(G)|}{3}}(m-3)^{\frac{|E(G)|}{3}} =m^n\left(\frac{m-3}{m}\right)^{\frac{|E(G)|}{3}} &\geq m^n\left(\frac{m-3}{m}\right)^{\frac{2n-4}{3}}\\
&=m^{\frac{n+4}{3}}(m-3)^{\frac{2n-4}{3}}.
\end{align*}
In particular, taking $m=4$ in the inequality above yields $P_{DP}(G,4)\geq 4^{(n+4)/3}\geq 4^{n/3}$. Finally, it is easy to see that $P_{DP}(G,4)\geq 4^{n/3}$ also holds when $n\in\{1,2\}$. This completes the proof.
\end{proof}

Next, we consider planar simple graphs without cycles of lengths 4 or 5. This family of graphs has received considerable attention in the graph coloring literature due in part to the now disproven conjecture of Steinberg that every such graph is 3-colorable (see~\cite{CHKL17,XZ25} and the references therein). Interestingly, we can establish the same lower bound on the DP color function for these graphs as we did for triangle-free planar graphs in Theorem~\ref{C7}.

\begin{cor}\label{cor:no45}
Suppose $G$ is an $n$-vertex, planar, simple graph with $n\geq 4$. If $G$ has no cycles of lengths 4 or 5, then for each integer $m\geq 4$,
\[P_{DP}(G,m)\geq m^{\frac{n+4}{3}}(m-3)^{\frac{2n-4}{3}}.\]
In particular, $P_{DP}(G,4)\geq 4^{(n+4)/3}$.
\end{cor}
\begin{proof}
We begin by showing that $|E(G)|\leq 2n-4$. Since we can add edges to $G$ to make it connected without introducing any new cycles, we may assume that $G$ is connected when establishing this bound. Suppose $B$ is a block of $G$ on at least four vertices. Consider a plane embedding of $B$. Since $B$ contains no cycles of lengths 4 or 5, each face of $B$ is either a triangular face or a face of length at least 6. Moreover, since $B$ has at least four vertices, if two triangular faces of $B$ share an edge, then their boundaries are distinct 3-cycles whose union contains a 4-cycle. Since $B$ contains no 4-cycle, no two triangular faces of $B$ share an edge.

Let $t$ be the number of triangular faces of $B$, let $p$ be the number of nontriangular faces of $B$, and let $s$ be the sum of the lengths of the nontriangular faces of $B$. Since no two triangular faces of $B$ share an edge, each of the $3t$ edges on the boundaries of triangular faces is also on the boundary of a nontriangular face. Consequently, $3t\leq s$. Also, since each nontriangular face has length at least 6, we know that $6p\leq s$. Thus, $4(t+p)=3t+t+4p\leq 3t+(s/3)+(2s/3)=3t+s=2|E(B)|$.  So, by Euler's formula, $|E(B)|\leq 2|V(B)|-4$.

Notice that $|E(B)|\leq 2|V(B)|-3$ for every block $B$ of $G$ since this inequality also holds when $B$ is a copy of $K_2$ or $K_3$. Suppose $B_1,\ldots,B_k$ are the blocks of $G$. If $k=1$, we have already established the desired bound on $|E(G)|$ since $n\geq 4$. So, suppose $k\geq 2$. Since $G$ is connected, we know that $\sum_{i=1}^k|V(B_i)|=n+k-1$ and each edge in $G$ belongs to exactly one block. Consequently,
\[|E(G)|=\sum_{i=1}^k|E(B_i)|\leq\sum_{i=1}^k(2|V(B_i)|-3)=2(n+k-1)-3k=2n-2-k\leq 2n-4.\]

Since every subgraph of $G$ is also a planar simple graph without cycles of lengths 4 or 5, the bound we just established implies that every subgraph of $G$ on at least four vertices has a vertex of degree at most 3. Since any simple graph on fewer than four vertices has maximum degree at most 2, we may conclude that $G$ is 3-degenerate. Consequently, by Theorem~\ref{genCon7}, for each integer $m\geq 4$,
\[P_{DP}(G,m)\geq m^n\left(\frac{m-3}{m}\right)^{\frac{|E(G)|}{3}}\geq m^n\left(\frac{m-3}{m}\right)^{\frac{2n-4}{3}}=m^{\frac{n+4}{3}}(m-3)^{\frac{2n-4}{3}}.\]
Taking $m=4$ in the inequality above completes the proof.
\end{proof}

It is worth noting that each family of planar graphs considered in Theorem 30 of~\cite{DKM23} is a subfamily of the family of planar simple graphs without cycles of lengths 4 or 5. Consequently, when $m\geq 4$ is a power of a prime, Corollary~\ref{cor:no45} improves upon each of the lower bounds on the DP color function established in Theorem 30 of~\cite{DKM23} for graphs on at least four vertices.

Finally, we consider planar simple graphs of girth at least 5. In~\cite{DKM22}, Dahlberg, Kaul, and the second-named author used an algebraic approach to show that if $G$ is a planar simple graph on $n$ vertices with girth at least 5, then $P_{DP}(G,3)\geq 3^{n/6}$. While our approach does not yield a nontrivial lower bound on $P_{DP}(G,3)$ for all such graphs since they need not be 2-degenerate, we can easily establish the following bounds.

\begin{cor}\label{cor:girth}
Suppose $G$ is a planar simple graph on $n$ vertices with $n\geq 4$. The following statements hold.
\begin{enumerate}[(i)]
    \item If $G$ has girth at least 5, then for each integer $m\geq 4$,
    \[P_{DP}(G,m)\geq m^{\frac{4n+10}{9}}(m-3)^{\frac{5n-10}{9}}.\]
    In particular, $P_{DP}(G,4)\geq 4^{(4n+10)/9}$.
    \item If $G$ has girth at least 6, then for each integer $m\geq 3$,
    \[P_{DP}(G,m)\geq m^{\frac{n+6}{4}}(m-2)^{\frac{3n-6}{4}}.\]
    In particular, $P_{DP}(G,3)\geq 3^{(n+6)/4}$.
\end{enumerate}
\end{cor}
\begin{proof}
By Euler's formula, if $G$ has girth at least 5, then $|E(G)|\leq 5(n-2)/3$. Similarly, if $G$ has girth at least 6, then $|E(G)|\leq 3(n-2)/2$. These bounds on the size of a planar simple graph also hold when $G$ is a forest since $n\geq 4$. By considering subgraphs on at least four vertices and noting that any simple graph on fewer than four vertices has maximum degree at most 2, we see that these bounds imply that every planar simple graph of girth at least 5 is 3-degenerate and every planar simple graph of girth at least 6 is 2-degenerate. Consequently, if $G$ has girth at least 5, then by Theorem~\ref{genCon7}, for each integer $m\geq 4$,
\[P_{DP}(G,m)\geq m^n\left(\frac{m-3}{m}\right)^{\frac{|E(G)|}{3}}\geq m^n\left(\frac{m-3}{m}\right)^{\frac{5(n-2)}{9}}=m^{\frac{4n+10}{9}}(m-3)^{\frac{5n-10}{9}}.\]
Similarly, if $G$ has girth at least 6, then by Theorem~\ref{genCon7}, for each integer $m\geq 3$,
\[P_{DP}(G,m)\geq m^n\left(\frac{m-2}{m}\right)^{\frac{|E(G)|}{2}}\geq m^n\left(\frac{m-2}{m}\right)^{\frac{3(n-2)}{4}}=m^{\frac{n+6}{4}}(m-2)^{\frac{3n-6}{4}}.\]
\end{proof}

It is worth noting that the lower bound on $P_{DP}(G,3)$ in Corollary~\ref{cor:girth}(ii) can also be obtained by applying the more general lower bound on $P_{DP}(G,3)$ established in~\cite{DKM22}.

\medskip

\noindent\textbf{Acknowledgment.} This paper grew out of a reading course on graph coloring that the first named author, an undergraduate, took with the second named author in preparation for joining the Coloring Research Group of South Alabama at the University of South Alabama. The authors gratefully acknowledge the support of the University of South Alabama.

\medskip

\noindent\textbf{Funding.} The authors received no specific funding for this research.

\medskip

\noindent\textbf{Competing interests.} The authors have no competing interests to declare.

\medskip

\noindent\textbf{Use of generative artificial intelligence.} During the preparation of this manuscript, the authors used Gemini (Google) between October and December 2026 for brainstorming, limited language editing, concept clarification, and proof checking. In December 2026, the second named author used ChatGPT (OpenAI) to assist with the development and preparation of the manuscript. Prior to the use of ChatGPT, the first named author had obtained a proof of the conjecture concerning exponentially many DP-4-colorings of triangle-free planar graphs, and the authors had discussed generalizations of this result. These discussions included the idea of concentrating the numbers of edges from vertices to preceding vertices in a degeneracy ordering at the endpoints 0 and $d$ of the relevant interval. The authors had also investigated applications of their results to various families of planar graphs. ChatGPT assisted with refining the statements and proofs of the general lower bounds and their sharpness in Section~\ref{proofs}, refining the proofs and presentation of the applications in Section~\ref{improvements}, proof checking, literature searches, and revisions to the exposition throughout the manuscript. The authors have reviewed and verified the mathematical arguments and take full responsibility for the correctness and content of the manuscript.

\bibliographystyle{hplain}
\bibliography{bibliography}{}

\end{document}